\documentclass[12pt,a4paper]{amsart}
\usepackage[margin=28mm]{geometry}
\usepackage[T1]{fontenc}
\usepackage{lmodern,amsmath,amssymb,amsthm,mathtools,microtype,booktabs,enumitem}
\usepackage{xcolor}
\usepackage[hidelinks]{hyperref}

\newcommand{\MMM}{\begingroup\color{black}}
\newcommand{\EEE}{\endgroup}

\newtheorem{theorem}{Theorem}[section]
\newtheorem{proposition}[theorem]{Proposition}
\newtheorem{lemma}[theorem]{Lemma}
\newtheorem{corollary}[theorem]{Corollary}
\theoremstyle{definition}

\theoremstyle{remark}
\newtheorem{remark}[theorem]{Remark}

\newcommand{\R}{\mathbb{R}}
\newcommand{\cof}{\operatorname{cof}}
\newcommand{\Div}{\operatorname{Div}}
\newcommand{\dv}{\operatorname{div}}
\newcommand{\tr}{\operatorname{tr}}
\newcommand{\dd}{\,\mathrm{d}}
\newcommand{\norm}[1]{\lVert #1\rVert}
\newcommand{\Hz}{H^1_0(\Omega;\R^3)}
\newcommand{\X}{\mathcal{X}}
\newcommand{\Y}{\mathcal{Y}}
\newcommand{\Cs}{\mathbb{C}_s}

\title[Non-uniqueness of smooth equilibria for the pure displacement problem]{Non-uniqueness of smooth equilibria for the pure displacement problem of strictly polyconvex elasticity on a ball}

\author{Martin Hor\'ak}
\address{M. Hor\'{a}k: Institute of Information Theory and Automation, Czech Academy of Sciences, Pod Vod\'arenskou v\v{e}\v{z}\'{\i}~4, 182~00 Praha~8, Czech Republic}

\author{Martin Kru\v{z}\'{\i}k}
\address{M. Kru\v{z}\'{\i}k: Institute of Information Theory and Automation, Czech Academy of Sciences, Pod Vod\'arenskou v\v{e}\v{z}\'{\i}~4, 182~00 Praha~8, Czech Republic}

\date{\today}


\begin{document}

\begin{abstract}
J.M. Ball asked whether sufficiently smooth equilibria of the pure displacement problem are unique when the stored energy is strictly polyconvex and the body is homeomorphic to a ball. De Lorenzis, Martin and Neff recently constructed a smooth, globally injective equilibrium of an isotropic, strictly polyconvex energy that is not a minimiser; whether the minimiser that exists under the same boundary values is a smooth equilibrium was left open. We show that the answer to Ball's question is negative already for smooth equilibria. First, we transfer their helical equilibrium to a Euclidean ball, with volume ratios between $45$ and $115$, and prove instability by an exact integral identity for the second variation and an explicit three-component test field. Second, rescaling the helix about the centre of the ball yields a family of exact equilibria joining a stable affine map to the unstable helix. A Rellich-type identity shows that every crossing of the linearised operator along this family is regular and destabilising, and a Lyapunov--Schmidt reduction in $H^4$ turns each crossing into a bifurcation point. The result is a pair of distinct real-analytic, globally injective, orientation-preserving equilibria with the same boundary values.
\end{abstract}

\maketitle

\section{Introduction}

Let $\Omega\subset\R^3$ be the reference configuration of a homogeneous hyperelastic body with stored energy $W$. A deformation $u\colon\overline\Omega\to\R^3$ is an equilibrium for the boundary values $g$ if
\begin{equation}\label{eq:EL}
\Div DW(Du)=0\quad\text{in }\Omega,\qquad u=g\quad\text{on }\partial\Omega .
\end{equation}
In his list of open problems in elasticity, Ball \cite[Problem~8]{Ball2002} asked whether sufficiently smooth equilibria of the pure displacement problem for a homogeneous body must be unique when the stored energy is strictly polyconvex and $\Omega$ is homeomorphic to a ball:

{\it "Prove or disprove the uniqueness of sufficiently smooth equilibrium solutions to pure displacement boundary-value problems for homogeneous bodies when the stored-energy function $W$ is strictly polyconvex and $\Omega$ is homeomorphic to a ball."}

In \cite[Section~1.4]{Ball2010} the question was restated for minimisers as well as for smooth equilibria, with the remark that the answer is probably negative. 
{\it "If $\Omega$ is homeomorphic to a ball, $\partial\Omega = \partial\Omega_1$, $W$ strictly polyconvex, are minimizers (or sufficiently smooth equilibrium solutions) unique?" }

\MMM For orientation-preserving affine boundary data, strict polyconvexity makes the affine deformation the unique global minimiser in $W^{1,3}(\Omega;\R^3)$ among maps of finite energy with the prescribed trace \cite{Ball1977}. On a star-shaped domain, this deformation is also the unique sufficiently smooth equilibrium \cite{KnopsStuart}. Uniqueness for sufficiently small strains was established in \cite{John,SpectorSpector}.\EEE{} \MMM Sivaloganathan and Spector \cite{SivaloganathanSpector} gave conditions, evaluated at a given equilibrium, under which it is the unique global minimiser.\EEE{} Non-uniqueness is known for strictly polyconvex integrands without the constraints of elasticity \cite{Spadaro}\MMM{} (equal dimensions, positive Jacobian and globally injective boundary values; see \cite{Ball2010,Dengler})\EEE{} and, through homotopy classes, on bodies that are not homeomorphic to a ball \cite{PostSivaloganathan}.

De Lorenzis, Martin and Neff \cite{DLMN} recently constructed, on a convex body with analytic boundary, a smooth equilibrium of an isotropic, strictly polyconvex energy of compressible Mooney--Rivlin type that is globally injective, has Jacobian bounded below, and is not a local minimiser. Ball's existence theory then provides a distinct global minimiser with the same boundary values. As the authors point out \cite[Section~4]{DLMN}, it is not known whether this minimiser is regular enough to solve the equilibrium equations, so the question of uniqueness of \emph{smooth equilibria} remains open after \cite{DLMN}. \MMM In fact, the minimiser is not known to satisfy even the weak form of \eqref{eq:EL}, which is itself one of Ball's open problems \cite[Problem~5]{Ball2002}. Since the helix is not a minimiser, \cite{DLMN} does not provide two minimisers either.\EEE

In this paper we close this gap. We use the energy and the helical deformation of \cite{DLMN}, but replace their reference body by a Euclidean ball and add a bifurcation argument along a homothetic family of exact equilibria. Throughout,
\begin{equation}\label{eq:constants}
x_c=(80,0,0),\qquad \Omega=B_R(x_c),\quad R=35,\qquad k=12,\qquad \varepsilon=10^{-6},
\end{equation}
and $W$ is the energy \eqref{eq:energy} below. The helical map is
\begin{equation}\label{eq:helix}
y(r,t,z)=(r\cos t,\ r\sin t,\ kt+z)^{\mathsf T},
\end{equation}
where $X=(r,t,z)$ are \emph{Cartesian} reference coordinates.

\begin{theorem}[Instability on a ball]\label{thm:instability}
The map $y$ is a real-analytic embedding of $\overline\Omega$ with $45\le\det Dy\le115$ and solves $\Div DW(Dy)=0$ in $\Omega$. There is a Lipschitz field $v\in H^1_0(\Omega;\R^3)$, supported in a compact subset of $\Omega$, with
\[
\int_\Omega D^2W(Dy)[Dv,Dv]\dd X<-0.23\int_\Omega |v_\perp|^2\dd X<0,
\]
where $v_\perp$ is the horizontal part of $v$. In particular $y$ is not a local minimiser of the energy, even with respect to perturbations that are small in $W^{1,\infty}$ and vanish near $\partial\Omega$.
\end{theorem}

For $s\in\R$ let $T_s(X)=x_c+s(X-x_c)$ and
\begin{equation}\label{eq:family}
y_s(X)=\int_0^1 Dy\big(x_c+\theta s(X-x_c)\big)(X-x_c)\dd\theta ,
\end{equation}
so that $y_s=(y\circ T_s-y(x_c))/s$ for $s\neq0$, $y_1=y-y(x_c)$, and $y_0$ is affine. Each $y_s$ with $s\in[0,1]$ is an exact equilibrium on $\Omega$ (Lemma~\ref{lem:family}). We call $s\in(0,1)$ a \emph{conjugate parameter} if the linearisation of \eqref{eq:EL} at $y_s$ has a nontrivial kernel in $H^1_0(\Omega;\R^3)$.

\begin{theorem}[Two smooth equilibria]\label{thm:main}
The set of conjugate parameters in $(0,1)$ is finite and nonempty. Let $s_*$ be any conjugate parameter, for example the smallest one. For every $\delta>0$ there are $s\in(s_*-\delta,s_*+\delta)$ and a map $u\colon\overline\Omega\to\R^3$ such that:
\begin{enumerate}[label=\textup{(\roman*)}]
\item $u$ and $y_s$ are both real-analytic on $\overline\Omega$, both satisfy $\Div DW(Du)=\Div DW(Dy_s)=0$ in $\Omega$, and $u=y_s$ on $\partial\Omega$;
\item $u\neq y_s$ and $\norm{u-y_s}_{C^2(\overline\Omega)}<\delta$;
\item $u$ and $y_s$ are globally injective on $\overline\Omega$ and $\det Du\ge44$, $\det Dy_s\ge45$.
\end{enumerate}
\end{theorem}

\begin{corollary}\label{cor:ball}
There exist an isotropic, objective, strictly polyconvex stored energy with $W(F)\to+\infty$ as $\det F\to0^+$, the ball $\Omega$, and boundary values $g$ that are the trace of a real-analytic embedding of $\overline\Omega$, such that the pure displacement problem \eqref{eq:EL} has two distinct real-analytic, globally injective, orientation-preserving solutions. The same holds for the stress-free normalisation of $W$ in \cite[Appendix~A]{DLMN}, which is nonnegative, vanishes exactly on $SO(3)$ and has Lam\'e moduli $\mu=1+\varepsilon$, $\lambda=0$.
\end{corollary}

\MMM The corollary answers Ball's Problem~8 \cite{Ball2002} in the negative. The version for minimisers in \cite{Ball2010} remains open (Section~\ref{sec:concluding}). The boundary values in Theorem~\ref{thm:main} belong to the explicit family $y_s|_{\partial\Omega}$; only the parameter $s$, which can be chosen arbitrarily close to $s_*$, is not given explicitly. The family starts at the affine map $y_0$, for which uniqueness holds by \cite{Ball1977,KnopsStuart}, and non-uniqueness appears near the first conjugate parameter, numerically $s_1\approx0.172$ (Section~\ref{sec:numerics}).\EEE

\subsection*{Method and relation to earlier work}
Theorem~\ref{thm:instability} improves \cite[Theorem~3.8]{DLMN} in three respects: the reference body is a ball rather than a box-like superellipsoid of aspect ratio of order $10^6$, the volume ratios lie in $[45,115]$ instead of $[99,3\times10^7]$, and the cofactor coefficient is $\varepsilon=10^{-6}$ instead of approximately $10^{-18}$. The proof rests on an exact identity (Lemma~\ref{lem:identity}) that isolates a nonnegative square in the second variation; a third displacement component makes this square vanish identically.

Theorem~\ref{thm:main} follows the shrinking-domain approach to the Morse index theorem of Smale \cite{Smale} and Uhlenbeck \cite{Uhlenbeck}, and its use in bifurcation theory by Portaluri and Waterstraat \cite{PortaluriWaterstraat2013,PortaluriWaterstraat2015}. Because $y_s$ restricted to $\Omega$ is, up to scaling, the helix restricted to the smaller ball $T_s(\Omega)$, the parameter $s$ shrinks the domain. Two difficulties are specific to elasticity. The energy is not differentiable on any open subset of $H^1$, and the equations are quasilinear. We therefore perform the Lyapunov--Schmidt reduction in $H^4\cap H^1_0$, where the polynomial part of the energy is smooth and coincides with $W$ near the family. The bifurcation theorem for regular crossings \cite{FPR,PejsachowiczWaterstraat} then applies to the reduced finite-dimensional functional.

The second equilibrium is not claimed to be a minimiser, and nothing is said about the regularity of the minimiser of \cite{DLMN}. \MMM For the helix $y$, the stretch in the $t$-direction is $|\partial_t y|=\sqrt{r^2+k^2}$, and the length of the horizontal projection of $\partial_t y$ is $r\in[45,115]$. The example is not intended to model a physical experiment.\EEE

\section{The energy and the helical equilibrium}

For $F\in\R^{3\times3}$ write $J=\det F$ and $\cof F$ for the cofactor matrix, so that $F^{\mathsf T}\cof F=J\,I$. Let
\begin{equation}\label{eq:energy}
W(F)=\begin{cases}\tfrac12|F|^2+\tfrac\varepsilon2|\cof F|^2+\tfrac12J^2+\beta(J), & J>0,\\ +\infty,& J\le0,\end{cases}
\end{equation}
with the barrier
\[
\beta(s)=\int_s^1(\nu-s)\,\nu^{-3}e^{-1/(1-\nu)}\dd\nu\quad(0<s<1),\qquad \beta(s)=0\quad(s\ge1).
\] Let $W_q(F)=\tfrac12|F|^2+\tfrac\varepsilon2|\cof F|^2+\tfrac12 J^2$ denote its polynomial part. The following facts are proved in \cite{DLMN}.

\begin{proposition}[{\cite[Lemma~3.1, Proposition~3.2, Lemma~2.7]{DLMN}}]\label{prop:energy}
\begin{enumerate}[label=\textup{(\alph*)}]
\item $W$ is smooth on $\{J>0\}$, objective and isotropic, and $W=W_q$ on $\{J\ge1\}$.
\item $W$ is strictly polyconvex: $W(F)=P(F,\cof F,\det F)$ with $P(F,K,j)=\tfrac12|F|^2+\tfrac\varepsilon2|K|^2+\tfrac12j^2+\beta(j)$ strictly convex on $\R^{3\times3}\times\R^{3\times3}\times(0,\infty)$.
\item $W(F)\to+\infty$ as $\det F\to0^+$.
\item For all $F,H\in\R^{3\times3}$,
\begin{equation}\label{eq:hessian}
D^2W_q(F)[H,H]=|H|^2+\varepsilon|D\cof(F)[H]|^2+2\varepsilon\,\cof F:\cof H+(\cof F:H)^2+2J\,F:\cof H .
\end{equation}
In particular $D^2W_q(F)[a\otimes n,a\otimes n]\ge|a|^2|n|^2$ for all $F$, $a$, $n$, and the same holds for $W$ whenever $\det F>0$.
\item $|D\cof(F)[H]|^2+2\cof F:\cof H\le3|F|^2|H|^2$.
\end{enumerate}
\end{proposition}

We also use two facts about null Lagrangians \cite[Lemma~2.3]{DLMN}. If $v\in H^1_0(\Omega;\R^3)$ and $c\in C^1(\overline\Omega)$, then for each entry of the cofactor matrix
\begin{equation}\label{eq:minor}
\Big|\int_\Omega c\,(\cof Dv)_{i\alpha}\dd X\Big|\le2\norm{Dc}_{L^\infty}\norm v_{L^2}\norm{Dv}_{L^2},
\end{equation}
and in particular $\int_\Omega\cof Dv\dd X=0$.

Let $e(t)=(\cos t,\sin t,0)^{\mathsf T}$, $n(t)=e'(t)$ and $e_3=(0,0,1)^{\mathsf T}$. For the map \eqref{eq:helix},
\begin{equation}\label{eq:Dy}
Dy=(e\mid rn+ke_3\mid e_3),\qquad \cof Dy=(re\mid n\mid re_3-kn),\qquad \det Dy=r .
\end{equation}

\begin{lemma}\label{lem:helix}
The map $y$ is a real-analytic embedding of $\overline\Omega$ with $45\le\det Dy\le115$ on $\overline\Omega$, it satisfies $\Div DW(Dy)=0$ in $\Omega$, and there is $c_0>0$ with $|y(X)-y(X')|\ge c_0|X-X'|$ for all $X,X'\in\overline\Omega$.
\end{lemma}

\begin{proof}
On $\overline\Omega$ we have $45\le r\le115$, so $W=W_q$ near $Dy$. The equation $\Div DW_q(Dy)=0$ holds wherever $r\ge1$, for every pitch $k$ and every $\varepsilon\ge0$ \cite[Proposition~3.5]{DLMN}. \MMM Indeed, for $F=Dy$,
\[
 DW_q(F)=F+\varepsilon F\big(|F|^2I-F^{\mathsf T}F\big)+r\,\cof F.
\]
The divergences of the first and third terms are $-re$ and $re$, respectively. In the middle term the $r$-derivative of the first column and the $t$-derivative of the second column cancel, and the third column is independent of $z$.\EEE{} If $y(X)=y(X')$, the horizontal components give $r=r'$ and $t'-t=2\pi m$ with $m\in\mathbb Z$, and the vertical component gives $z-z'=2\pi km$. Since $|z-z'|\le70<24\pi=2\pi k$, we get $m=0$ and $X=X'$. The bi-Lipschitz bound follows from injectivity, invertibility of $Dy$, compactness and convexity of $\overline\Omega$, exactly as in \cite[Lemma~3.4]{DLMN}.
\end{proof}

\section{An identity for the second variation}

For $v\in\Hz$ put $H=Dv$, $j_1=\cof Dy:H$, $j_2=2\,Dy:\cof H$ and $K_1=D\cof(Dy)[H]$. \MMM We first compute the second variation of $I(u)=\int_\Omega W(Du)\dd X$ at $y$ for $v\in C_c^\infty(\Omega;\R^3)$. Since $W=W_q$ near $Dy$, equations \eqref{eq:hessian} and \eqref{eq:Dy} give\EEE
\begin{equation}\label{eq:Q}
Q(v)=\int_\Omega\Big(|H|^2+j_1^2+r\,j_2+\varepsilon\big(|K_1|^2+2\cof Dy:\cof H\big)\Big)\dd X .
\end{equation}
\MMM The coefficients in \eqref{eq:Q} are bounded. Hence $Q$ extends uniquely to a continuous quadratic form on $\Hz$. We use this extension throughout, since $I(y+hv)$ need not be finite for arbitrary $v\in\Hz$ and small nonzero $h$.\EEE{} Write $v=A\,e(t)+B\,n(t)+C\,e_3$ and $v_\perp=A\,e(t)+B\,n(t)$.

\begin{lemma}\label{lem:identity}
For every $v\in\Hz$,
\begin{equation}\label{eq:identity}
Q(v)=\int_\Omega\Big(|Dv|^2-|v_\perp|^2+(j_1-A)^2\Big)\dd X+\varepsilon\int_\Omega\big(|K_1|^2+2\cof Dy:\cof Dv\big)\dd X .
\end{equation}
\end{lemma}

\begin{proof}
All terms are continuous quadratic forms on $\Hz$, so it suffices to take $v\in C_c^\infty(\Omega;\R^3)$. Let $\omega=y(\Omega)$, $w=v\circ y^{-1}$ and $p(x)=(x_1^2+x_2^2)^{1/2}$, which is smooth on $\overline\omega$ because $p\circ y=r\ge45$. From $Dv=(Dw\circ y)\,Dy$, $\cof(Dw\,Dy)=\cof Dw\,\cof Dy$ and $\cof Dy=J\,Dy^{-\mathsf T}$ we obtain, with $J=\det Dy=r$,
\[
j_1=J\,(\dv w)\circ y,\qquad j_2=2J\,\tr(\cof Dw)\circ y=J\big[(\dv w)^2-\tr\big((Dw)^2\big)\big]\circ y .
\]
The bracket equals $\dv\big(w\,\dv w-(Dw)w\big)$. Since $\dd x=J\dd X$ and $w$ has compact support in $\omega$, two integrations by parts give
\[
\int_\Omega r\,j_2\dd X=\int_\omega p\,\dv\big(w\dv w-(Dw)w\big)\dd x=-\int_\omega\Big(D^2p[w,w]+2(\nabla p\cdot w)\dv w\Big)\dd x .
\]
At $x=y(X)$ we have $\nabla p=e(t)$ and $D^2p=n(t)\otimes n(t)/r$, hence $\nabla p\cdot w=A$ and $D^2p[w,w]=B^2/r$. Returning to the reference configuration,
\[
\int_\Omega r\,j_2\dd X=-\int_\Omega\big(B^2+2A\,j_1\big)\dd X .
\]
Inserting this into \eqref{eq:Q} and completing the square $j_1^2-2Aj_1=(j_1-A)^2-A^2$ gives \eqref{eq:identity}.
\end{proof}

The negative term $-|v_\perp|^2$ is the source of instability; the square $(j_1-A)^2$ is the obstruction. \MMM For the two-component field of \cite{DLMN} the square is not small: with $k=10$ as there, it contributes about $0.69\norm{v}^2$, against $\norm{Dv}^2-\norm{v_\perp}^2\approx-0.73\norm{v}^2$, which leaves the margin $-0.038\norm{v}^2$ of \cite[(3.13)]{DLMN}.\EEE{} A third component removes it pointwise.

\section{An explicit negative direction: proof of Theorem~\ref{thm:instability}}

Let $L_r=30$, $L_t=2\pi$, $L_z=10$ and $\mathcal B=\{|r-80|<L_r,\ |t|<L_t,\ |z|<L_z\}$. Since $L_r^2+L_t^2+L_z^2<35^2$, the closure of $\mathcal B$ lies in $\Omega$. On $\mathcal B$ define
\begin{gather*}
f(r)=\cos^2\Big(\frac{\pi(r-80)}{2L_r}\Big),\quad g(t)=\cos^2\Big(\frac{\pi t}{2L_t}\Big),\quad \chi(z)=\sin\Big(\frac{\pi z}{L_z}\Big),\quad p(z)=-\frac{L_z}{\pi}\Big(1+\cos\frac{\pi z}{L_z}\Big),\\
U=f(r)g(t)\cos(t/2),\qquad V=-f(r)g(t)\sin(t/2),
\end{gather*}
so that $p'=\chi$ and $p(\pm L_z)=\chi(\pm L_z)=0$. Set
\begin{equation}\label{eq:testfield}
A=U\chi,\qquad B=V\chi,\qquad C=\frac{kV}{r}\chi-\Big(\partial_rU+\frac{\partial_tV}{r}\Big)p,
\end{equation}
and $v=Ae+Bn+Ce_3$ on $\mathcal B$, $v=0$ on $\Omega\setminus\mathcal B$. The functions $f,f'$ vanish on the faces $|r-80|=L_r$, the functions $g,g'$ on the faces $|t|=L_t$, and $\chi,p$ on the faces $|z|=L_z$. Hence $A$, $B$ and $C$ vanish on $\partial\mathcal B$, and $v$ is Lipschitz with compact support in $\Omega$. Its horizontal part is $v_\perp=f g\chi\, e(t/2)$.

\begin{lemma}\label{lem:j1}
$j_1=A$ on $\mathcal B$.
\end{lemma}

\begin{proof}
In the moving frame $(e,n,e_3)$ the columns of $Dv$ are $(\partial_rA,\partial_rB,\partial_rC)$, $(\partial_tA-B,\partial_tB+A,\partial_tC)$ and $(\partial_zA,\partial_zB,\partial_zC)$. Pairing with the columns of $\cof Dy$ in \eqref{eq:Dy} gives
\[
j_1=r\,\partial_rA+\partial_tB+A+r\,\partial_zC-k\,\partial_zB .
\]
By \eqref{eq:testfield}, $r\,\partial_zC=kV\chi'-r\,\partial_rU\,\chi-\partial_tV\,\chi=k\,\partial_zB-r\,\partial_rA-\partial_tB$.
\end{proof}

\begin{proof}[Proof of Theorem~\ref{thm:instability}]
Lemma~\ref{lem:helix} gives the first assertion. By Lemmas~\ref{lem:identity} and \ref{lem:j1}, and Proposition~\ref{prop:energy}(e) with $|Dy|^2=r^2+k^2+2\le110^2+146=12246$ on $\mathcal B$,
\begin{equation}\label{eq:Qbound}
Q(v)\le\big(1+3\varepsilon\cdot12246\big)\norm{Dv}^2-\norm{v_\perp}^2 ,
\end{equation}
with $L^2(\Omega)$ norms. Write $\mathcal N=\norm{v_\perp}=\norm f\norm g\norm\chi$, the one-dimensional norms being taken over $|r-80|<L_r$, $|t|<L_t$, $|z|<L_z$. Direct integration gives
\[
\frac{\norm{f'}}{\norm f}=\frac{\pi}{\sqrt3L_r}=:d_1,\quad
\frac{\norm{f''}}{\norm f}=\frac{\pi^2}{\sqrt3L_r^2}=:d_2,\quad
\frac{\norm{g'}}{\norm g}=\frac{\pi}{\sqrt3L_t}=:a_1,\quad
\frac{\norm{g''}}{\norm g}=\frac{\pi^2}{\sqrt3L_t^2}=:a_2,
\]
\[
\frac{\norm{\chi'}}{\norm\chi}=\frac{\pi}{L_z}=:z_1,\qquad \frac{\norm p}{\norm\chi}=\frac{\sqrt3L_z}{\pi}=:P_0 .
\]
Since $\partial_t\big(g\,e(t/2)\big)=g'\,e(t/2)+\tfrac12g\,n(t/2)$ with orthogonal summands,
\[
\norm{Dv_\perp}^2=h_0\,\mathcal N^2,\qquad h_0=d_1^2+a_1^2+\tfrac14+z_1^2 .
\]
The first and second $t$-derivatives of $g\cos(t/2)$ and $g\sin(t/2)$ have $L^2$ norms at most $t_1\norm g$ and $t_2\norm g$, where $t_1=a_1+\frac12$ and $t_2=a_2+a_1+\frac14$. Differentiating \eqref{eq:testfield},
\begin{align*}
\partial_rC&=k\big(\partial_rV/r-V/r^2\big)\chi-\big(\partial_r^2U+\partial_r\partial_tV/r-\partial_tV/r^2\big)p,\\
\partial_tC&=k\,\partial_tV\chi/r-\big(\partial_r\partial_tU+\partial_t^2V/r\big)p,\\
\partial_zC&=kV\chi'/r-\big(\partial_rU+\partial_tV/r\big)\chi .
\end{align*}
Using $r\ge m_0:=50$ on $\mathcal B$, separation of variables and the triangle inequality,
\begin{align*}
\norm{\partial_rC}/\mathcal N&\le c_r:=k\big(d_1/m_0+1/m_0^2\big)+P_0\big(d_2+d_1t_1/m_0+t_1/m_0^2\big),\\
\norm{\partial_tC}/\mathcal N&\le c_t:=k\,t_1/m_0+P_0\big(d_1t_1+t_2/m_0\big),\\
\norm{\partial_zC}/\mathcal N&\le c_z:=k\,z_1/m_0+d_1+t_1/m_0 .
\end{align*}
Since $|Dv|^2=|Dv_\perp|^2+|\nabla C|^2$ pointwise, $\norm{Dv}^2\le(h_0+c_r^2+c_t^2+c_z^2)\mathcal N^2$. With $3.14159<\pi<3.14160$ and $1.73205<\sqrt3<1.73206$ one finds $h_0<0.436$, $c_r<0.062$, $c_t<0.528$ and $c_z<0.152$. By \eqref{eq:Qbound},
\[
\frac{Q(v)}{\mathcal N^2}<1.036738\,\big(0.436+0.062^2+0.528^2+0.152^2\big)-1<-0.23 .
\]
Finally, $Dv$ is bounded, so $\det(Dy+h\,Dv)>1$ for $|h|$ small. For such $h$ the energy is polynomial along $y+hv$ and
\[
I(y+hv)-I(y)=\tfrac{h^2}{2}Q(v)+O(h^3),
\]
which is negative for small $h\neq0$. The perturbation $hv$ vanishes near $\partial\Omega$ and tends to zero in $W^{1,\infty}$.
\end{proof}

\section{The homothetic family}

Let $Z=X-x_c$ and $I_0=(-\tfrac12,\tfrac32)$. For $s\in I_0$ let $y_s$ be given by \eqref{eq:family} and $F_s=Dy_s$. Since $y$ is entire, $s\mapsto y_s$ is real-analytic with values in $C^m(\overline\Omega;\R^3)$ for every $m$, and $F_s(X)=Dy(T_sX)$. In particular $\det F_s(X)=80+s(r-80)\ge27.5$ on $\overline\Omega$.

\begin{lemma}\label{lem:family}
\begin{enumerate}[label=\textup{(\alph*)}]
\item $\Div DW_q(F_s)=0$ in $\Omega$ for every $s\in I_0$.
\item For $s\in[0,1]$, $45\le\det F_s\le115$, $y_s$ is a real-analytic embedding of $\overline\Omega$, and $|y_s(X)-y_s(X')|\ge c_0|X-X'|$ with $c_0$ from Lemma~\ref{lem:helix}.
\item Let $q_s(v)=\int_\Omega\Cs[Dv,Dv]\dd X$ with $\Cs=D^2W_q(F_s)$. Then $q_0(v)\ge\norm{Dv}^2$ for all $v\in\Hz$.
\item There is $C_G\ge0$ such that $q_s(v)\ge\frac12\norm{Dv}^2-C_G\norm v^2$ for all $v\in\Hz$ and $s\in\overline{I_0}$.
\end{enumerate}
\end{lemma}

\begin{proof}
(a) $\Div_X DW_q(F_s)(X)=s\,(\Div DW_q(Dy))(T_sX)$, and $T_s(\overline\Omega)\subset\{r\ge1\}$ for $s\in I_0$. (b) For $s\in(0,1]$, $T_s$ maps $\overline\Omega$ into itself and $|y_s(X)-y_s(X')|=s^{-1}|y(T_sX)-y(T_sX')|\ge c_0|X-X'|$; let $s\to0$ for $s=0$. (c) \MMM Since $F_0=Dy(x_c)$ is constant, the third and fifth terms in \eqref{eq:hessian}, namely $2\varepsilon\,\cof F_0:\cof Dv$ and $2(\det F_0)F_0:\cof Dv$, integrate to zero by \eqref{eq:minor}. Thus
\[
 q_0(v)=\int_\Omega\Big(|Dv|^2+\varepsilon|D\cof(F_0)[Dv]|^2+(\cof F_0:Dv)^2\Big)\dd X
 \ge \norm{Dv}^2 .
\]\EEE{} (d) The coefficient $c=2(\varepsilon\cof F_s+\det F_s\,F_s)$ of $\cof Dv$ in \eqref{eq:hessian} is bounded in $C^1(\overline\Omega)$ uniformly in $s$. By \eqref{eq:minor}, the integral of this term is at least $-C_1\norm v\norm{Dv}\ge-\frac12\norm{Dv}^2-\frac12C_1^2\norm v^2$, and the other terms are at least $|Dv|^2$.
\end{proof}

We write $L_sw=-\Div(\Cs Dw)$, so that $\langle L_sw,\phi\rangle=q_s(w,\phi)$ for $w\in H^2$ and $\phi\in\Hz$. Let $\mathcal K_s=\{v\in\Hz:\ q_s(v,\phi)=0\ \forall\phi\in\Hz\}$. By Proposition~\ref{prop:energy}(d) the operator $L_s$ is strongly elliptic with coefficients in $C^\infty(\overline\Omega)$, so $\mathcal K_s\subset C^\infty(\overline\Omega)$ by elliptic regularity \cite[Theorem~4.18]{McLean}, and $\dim\mathcal K_s<\infty$ by Lemma~\ref{lem:family}(d).

\section{A Rellich identity and regular crossings}\label{sec:rellich}

\begin{proposition}\label{prop:rellich}
Let $s\in I_0\setminus\{0\}$ and $v\in\mathcal K_s$. Then
\begin{equation}\label{eq:rellich}
s\int_\Omega\partial_s\Cs[Dv,Dv]\dd X=-R\int_{\partial\Omega}\Cs[\partial_nv\otimes n,\partial_nv\otimes n]\dd S .
\end{equation}
If $s>0$ and $v\neq0$, the left-hand side is strictly negative.
\end{proposition}

\begin{proof}
Since $\Cs(X)=D^2W_q(Dy(x_c+sZ))$, we have $s\,\partial_s\Cs=Z\cdot D_X\Cs$. Let $e_v=\Cs[Dv,Dv]$ and $\zeta=(Z\cdot D)v$. As $v$ is smooth up to the boundary and vanishes there, $Dv=\partial_nv\otimes n$ and $\zeta=(Z\cdot n)\,\partial_nv$ on $\partial\Omega$. Testing $\Div(\Cs Dv)=0$ with $\zeta$ gives
\[
\int_\Omega\Cs[Dv,D\zeta]\dd X=\int_{\partial\Omega}(\Cs Dv\,n)\cdot\zeta\dd S=\int_{\partial\Omega}(Z\cdot n)\,e_v\dd S=:B_v .
\]
On the other hand $D\zeta=Dv+(Z\cdot D)Dv$ and $(Z\cdot D)e_v=(Z\cdot D_X\Cs)[Dv,Dv]+2\Cs[Dv,(Z\cdot D)Dv]$. Since $\dv Z=3$,
\[
\int_\Omega\Cs[Dv,D\zeta]\dd X=q_s(v)+\tfrac12\big(B_v-3q_s(v)\big)-\tfrac s2\int_\Omega\partial_s\Cs[Dv,Dv]\dd X .
\]
Because $q_s(v)=0$, comparing the two expressions gives \eqref{eq:rellich}, using $Z\cdot n=R$ on $\partial\Omega$.

By Proposition~\ref{prop:energy}(d) the right-hand side of \eqref{eq:rellich} is at most $-R\norm{\partial_nv}_{L^2(\partial\Omega)}^2$. Suppose it vanishes. Then $v$ and $Dv$ vanish on $\partial\Omega$. The coefficients $D^2W_q(Dy(x_c+sZ))$ are real-analytic on all of $\R^3$ and satisfy the Legendre--Hadamard condition with constant $1$ everywhere, by Proposition~\ref{prop:energy}(d). Let $\tilde v$ be the extension of $v$ by zero to a ball $\Omega'\Supset\Omega$. For $\phi\in C_c^\infty(\Omega')$,
\[
\int_{\Omega'}\Cs[D\tilde v,D\phi]\dd X=\int_{\partial\Omega}(\Cs Dv\,n)\cdot\phi\dd S-\int_\Omega\Div(\Cs Dv)\cdot\phi\dd X=0,
\]
because $Dv=0$ on $\partial\Omega$. So $\tilde v$ is a weak solution of a strongly elliptic system with analytic coefficients on $\Omega'$. It is real-analytic by \cite{MorreyNirenberg}, vanishes on the open set $\Omega'\setminus\overline\Omega$, and hence vanishes identically. Thus $v=0$.
\end{proof}

\section{Reduction to finite dimensions}\label{sec:reduction}

Let $(e_j)$ be an $L^2$-orthonormal basis of eigenfunctions of the componentwise Dirichlet Laplacian on $\Omega$, with eigenvalues $0<\lambda_1\le\lambda_2\le\dots$. They belong to $C^\infty(\overline\Omega;\R^3)$. Fix $N$ with $\lambda_{N+1}\ge4C_G$, and let $E=\operatorname{span}\{e_1,\dots,e_N\}$, $P$ the $L^2$-orthogonal projection onto $E$ and $V=\Hz\cap E^\perp$. By Lemma~\ref{lem:family}(d) and $\norm{Dw}^2\ge\lambda_{N+1}\norm w^2$ on $V$,
\begin{equation}\label{eq:coercive}
q_s(w)\ge\tfrac14\norm{Dw}^2\qquad(w\in V,\ s\in I_0).
\end{equation}
Let $\X=H^4(\Omega;\R^3)\cap\Hz$, $\Y=H^2(\Omega;\R^3)$, $\X_\perp=\X\cap E^\perp$ and $\Y_\perp=\Y\cap E^\perp$. The intersection with $\Hz$ prescribes only the trace. Since $H^3(\Omega)$ is an algebra and $W_q$ is a polynomial,
\[
\mathcal R\colon I_0\times\X\to\Y,\qquad \mathcal R(s,v)=-\Div DW_q(F_s+Dv),
\]
is of class $C^\infty$, $\mathcal R(s,0)=0$ by Lemma~\ref{lem:family}(a), and $D_v\mathcal R(s,0)=L_s$. Moreover $\X\hookrightarrow C^{2,\alpha}(\overline\Omega)$ for $\alpha<\frac12$.

\begin{lemma}\label{lem:iso}
For each $s\in I_0$, $(I-P)L_s\colon\X_\perp\to\Y_\perp$ is an isomorphism, and the norms of the inverses are bounded on compact subsets of $I_0$.
\end{lemma}

\begin{proof}
Let $f\in\Y_\perp$. By \eqref{eq:coercive} and the Lax--Milgram lemma there is a unique $w\in V$ with $q_s(w,\phi)=(f,\phi)$ for all $\phi\in V$. Decomposing an arbitrary $\phi\in\Hz$ as $\phi=P\phi+(I-P)\phi$ shows that $L_sw=f+e$ weakly, with $e=\sum_{j\le N}\big(q_s(w,e_j)-(f,e_j)\big)e_j\in E$. As $f+e\in H^2$, global regularity for strongly elliptic systems with smooth coefficients on smooth domains \cite[Theorem~4.18]{McLean} gives $w\in H^4$. Hence $w\in\X_\perp$ and $(I-P)L_sw=f$. Injectivity follows from \eqref{eq:coercive}: if $(I-P)L_sw=0$ with $w\in\X_\perp$, then $q_s(w,w)=(L_sw,w)=0$. Boundedness of the inverse follows from the open mapping theorem, and local uniformity from continuity of $s\mapsto L_s$ in operator norm.
\end{proof}

By the implicit function theorem there are an open interval $I\Supset[0,1]$, a ball $U\subset E$ about $0$ and a $C^\infty$ map $h\colon I\times U\to\X_\perp$ with $h(s,0)=0$ such that, for $(s,z)\in I\times U$ and small $w\in\X_\perp$,
\begin{equation}\label{eq:ift}
(I-P)\mathcal R(s,z+w)=0\iff w=h(s,z).
\end{equation}
(The local solutions near the points $(s,0)$ agree on overlaps by uniqueness and are glued using compactness of $[0,1]$.) Shrinking $U$, we may assume that $\det(F_s+D(z+h(s,z)))>1$ on $\overline\Omega$, so that $W$ and $W_q$ agree along all maps considered. Define
\[
\Phi(s,z)=\int_\Omega\Big(W_q\big(F_s+D(z+h(s,z))\big)-W_q(F_s)\Big)\dd X,\qquad (s,z)\in I\times U .
\]

\begin{lemma}\label{lem:reduced}
\begin{enumerate}[label=\textup{(\alph*)}]
\item $D_z\Phi(s,z)\xi=\big(\mathcal R(s,z+h(s,z)),\xi\big)_{L^2}$ for $\xi\in E$. Hence $D_z\Phi(s,z)=0$ if and only if $\mathcal R(s,z+h(s,z))=0$.
\item Let $H_s=D_zh(s,0)$ and $S_s=D_z^2\Phi(s,0)$. Then $q_s(\xi+H_s\xi,w)=0$ for $w\in V$, and
\[
q_s(\xi+w)=S_s[\xi,\xi]+q_s(w-H_s\xi)\qquad(\xi\in E,\ w\in V).
\]
In particular $q_s$ and $S_s$ have the same Morse index.
\item The map $\xi\mapsto\xi+H_s\xi$ is an isomorphism from $\ker S_s$ onto $\mathcal K_s$, and for $\xi\in\ker S_s$
\[
\partial_sS_s[\xi,\xi]=\int_\Omega\partial_s\Cs[Dv,Dv]\dd X,\qquad v=\xi+H_s\xi .
\]
\end{enumerate}
\end{lemma}

\begin{proof}
(a) Let $v=z+h(s,z)$. Since $\xi+D_zh(s,z)\xi\in H^1_0$, integration by parts gives $D_z\Phi(s,z)\xi=(\mathcal R(s,v),\xi+D_zh(s,z)\xi)$. By \eqref{eq:ift}, $\mathcal R(s,v)\in E$, while $D_zh(s,z)\xi\in E^\perp$. If $(\mathcal R(s,v),\xi)=0$ for all $\xi\in E$, then $\mathcal R(s,v)=0$.

(b) Differentiating \eqref{eq:ift} at $z=0$ gives $(I-P)L_s(\xi+H_s\xi)=0$, that is, $q_s(\xi+H_s\xi,w)=0$ for $w\in V$. Since $\mathcal R(s,0)=0$, the second derivative of $\Phi$ at $z=0$ is $S_s[\xi,\xi]=q_s(\xi+H_s\xi)$. Expanding $q_s\big((\xi+H_s\xi)+(w-H_s\xi)\big)$ and using $w-H_s\xi\in V$ gives the decomposition. If $q_s$ is negative on a subspace $\Sigma$, then $P$ is injective on $\Sigma$ by \eqref{eq:coercive}, and $S_s$ is negative on $P\Sigma$. Conversely, if $S_s$ is negative on a subspace $\Sigma'$, then $q_s$ is negative on $\{\xi+H_s\xi:\xi\in\Sigma'\}$.

(c) By (b), $q_s(\xi+H_s\xi,\eta+w)=S_s(\xi,\eta)$ for $\eta\in E$, $w\in V$. Hence $\xi\in\ker S_s$ implies $\xi+H_s\xi\in\mathcal K_s$. Conversely, if $v=\xi+w\in\mathcal K_s$ with $\xi=Pv$, then $q_s(\xi+w,\cdot)=0$ on $V$, which by \eqref{eq:coercive} determines $w$ uniquely; since $\xi+H_s\xi$ has the same property, $w=H_s\xi$, and then $S_s(\xi,\cdot)=0$. Finally, $\partial_sS_s[\xi,\xi]=\partial_sq_s[v]+2q_s(v,\partial_sH_s\xi)$, and the last term vanishes for $v\in\mathcal K_s$ because $\partial_sH_s\xi\in\Hz$.
\end{proof}

\section{Bifurcation: proof of Theorem~\ref{thm:main}}

We use the following finite-dimensional version of the bifurcation theorem for regular crossings.

\begin{theorem}[{\cite[Theorem~1 and Theorem~4.1]{FPR}, \cite[Theorem~2.1]{PortaluriWaterstraat2013}}]\label{thm:bif}
Let $I\subset\R$ be an open interval, $U\subset\R^N$ an open ball about $0$, and $\Phi\in C^2(I\times U)$ with $D_z\Phi(s,0)=0$ for all $s\in I$. \MMM Assume that the path $s\mapsto S_s=D_z^2\Phi(s,0)$ is of class $C^1$. Suppose that $s_*\in I$ satisfies\EEE{} $\ker S_{s_*}\neq\{0\}$ and the crossing form $\xi\mapsto\partial_sS_s[\xi,\xi]|_{s=s_*}$ is nondegenerate on $\ker S_{s_*}$ with nonzero signature. Then $s_*$ is a bifurcation point: every neighbourhood of $(s_*,0)$ contains $(s,z)$ with $z\neq0$ and $D_z\Phi(s,z)=0$.
\end{theorem}

The cited results are formulated on an infinite-dimensional separable Hilbert space $\mathcal H$. \MMM Choose $\chi\in C_c^\infty(U)$ equal to one near $0$ and extend $\chi(z)\Phi(s,z)$ by zero outside $U$. On $\R^N\oplus\mathcal H$ consider
\[
  \widetilde\Phi(s,z,w)=\chi(z)\Phi(s,z)+\tfrac12\norm w^2 .
\]
Near $(s_*,0,0)$ the critical point equations in $(z,w)$ reduce to $D_z\Phi(s,z)=0$ and $w=0$. The Hessian at $(0,0)$ is $S_s\oplus I_{\mathcal H}$, so the crossing form is unchanged.\EEE{} A direct finite-dimensional proof is also standard. \MMM A regular crossing is isolated. Let $\Gamma_*$ denote the restriction of $\dot S_{s_*}$ to $\ker S_{s_*}$ and let $\operatorname{sign}\Gamma_*$ denote its signature. For all sufficiently small $\eta>0$,
\[
 \operatorname{ind} S_{s_*+\eta}-\operatorname{ind} S_{s_*-\eta}
 =-\operatorname{sign}\Gamma_* .
\]
Indeed, each negative eigenvalue of $\Gamma_*$ corresponds to an eigenvalue of $S_s$ passing from positive to negative as $s$ increases, and conversely for a positive eigenvalue of $\Gamma_*$.\EEE{} If $0$ remained an isolated critical point of $\Phi(s,\cdot)$, uniformly for $s$ near $s_*$, its critical groups would be independent of $s$ \cite[Chapter~I, \S5]{Chang}. For nondegenerate $S_s$ they are concentrated in the degree equal to the Morse index, a contradiction.

\begin{proof}[Proof of Theorem~\ref{thm:main}]
\emph{Conjugate parameters.} By Lemma~\ref{lem:reduced}(c), $s$ is a conjugate parameter if and only if $S_s$ is singular, and by Proposition~\ref{prop:rellich} and Lemma~\ref{lem:reduced}(c) the crossing form at every such $s\in(0,1]$ is negative definite on $\ker S_s$. Regular crossings are isolated: by first-order perturbation theory for symmetric matrices \cite[Chapter~II]{Kato}, the eigenvalues of $S_s$ near zero are $(s-s')\mu_i+o(s-s')$ near a crossing $s'$, where the $\mu_i\neq0$ are the eigenvalues of the crossing form on $\ker S_{s'}$ (see also \cite{RobbinSalamon}). So the conjugate parameters cannot accumulate in $(0,1]$. They cannot accumulate at $0$ either, since $S_0$ is positive definite by Lemma~\ref{lem:family}(c) and Lemma~\ref{lem:reduced}(b). Hence there are finitely many. By Theorem~\ref{thm:instability} and Lemma~\ref{lem:reduced}(b), $S_1$ has a negative eigenvalue, while $S_0$ is positive definite. By continuity, $s_1=\inf\{s\in[0,1]:S_s\text{ has a nonpositive eigenvalue}\}$ lies in $(0,1)$ and $S_{s_1}$ is singular. So the set is nonempty.

\emph{Bifurcation.} \MMM The path $s\mapsto S_s$ is $C^\infty$ by the construction of $\Phi$ in Section~\ref{sec:reduction}.\EEE{} Let $s_*$ be a conjugate parameter. The crossing form at $s_*$ is negative definite on $\ker S_{s_*}$, hence nondegenerate with signature $-\dim\mathcal K_{s_*}\neq0$. By Theorem~\ref{thm:bif} there are $(s_j,z_j)\to(s_*,0)$ with $z_j\neq0$ and $D_z\Phi(s_j,z_j)=0$. Let $v_j=z_j+h(s_j,z_j)$. By Lemma~\ref{lem:reduced}(a), $\mathcal R(s_j,v_j)=0$. Moreover $v_j\in\Hz$, $Pv_j=z_j\neq0$, and $v_j\to0$ in $\X$, hence in $C^{2,\alpha}(\overline\Omega)$.

\emph{Admissibility.} Put $u_j=y_{s_j}+v_j$. Then $u_j=y_{s_j}$ on $\partial\Omega$ and $u_j\neq y_{s_j}$. For large $j$ we have $s_j\in(0,1)$, $\det Du_j\ge\det F_{s_j}-o(1)\ge44$, and $W=W_q$ near $Du_j$, so $\Div DW(Du_j)=0$. Since $\Omega$ is convex and $\norm{Dv_j}_{L^\infty}\to0$,
\[
|u_j(X)-u_j(X')|\ge\big(c_0-\norm{Dv_j}_{L^\infty}\big)|X-X'|>0\qquad(X\neq X'),
\]
so $u_j$ is globally injective on $\overline\Omega$, and so is $y_{s_j}$ by Lemma~\ref{lem:family}(b).

\emph{Regularity.} $u_j\in C^{2,\alpha}(\overline\Omega)$ is a classical solution of a quasilinear system with polynomial, hence analytic, structure that is strongly elliptic along $u_j$ by Proposition~\ref{prop:energy}(d). The boundary $\partial\Omega$ and the data $y_{s_j}|_{\partial\Omega}$ are analytic. \MMM Strong ellipticity of the linearised system implies that the Dirichlet boundary conditions satisfy the complementing condition \cite[Theorem~6.5.5]{Morrey}. The interior and boundary analyticity theorems \cite[Theorems~6.7.6 and~$6.7.6'$]{Morrey} therefore give real analyticity of $u_j$ up to the boundary (see also \cite{ADN2} for the boundary estimates).\EEE{} Choosing $j$ large gives (i)--(iii) with $s=s_j$ and $u=u_j$.
\end{proof}

\begin{proof}[Proof of Corollary~\ref{cor:ball}]
Take $W$ from \eqref{eq:energy}, $s$ and $u$ from Theorem~\ref{thm:main}, and $g=y_s|_{\partial\Omega}$. The properties of $W$ are those of Proposition~\ref{prop:energy}. \MMM For the stress-free normalisation
\[
  \widehat W(F)=W(F)-W(I)-(2+2\varepsilon)(\det F-1)
\]
the Piola identity leaves \eqref{eq:EL} unchanged. The correction is affine in the determinant and preserves strict polyconvexity. For completeness, put $\tau=(\det F)^{1/3}>0$. Applying the arithmetic--geometric mean inequality to the squared singular values of $F$ and $\cof F$ gives $|F|^2\ge3\tau^2$ and $|\cof F|^2\ge3\tau^4$. Hence
\[
 2\widehat W(F)\ge
 (\tau-1)^2\Big[\tau^2(\tau^2+2\tau+3)+\varepsilon(3\tau^2+2\tau+1)\Big]+2\beta(\tau^3).
\]
Thus $\widehat W(F)=0$ requires $\tau=1$ and equality of the three singular values, and conversely every $F\in SO(3)$ has zero energy. Finally, $D^2\widehat W(I)[H,H]=2(1+\varepsilon)|\operatorname{sym} H|^2$ by \cite[Proposition~A.1]{DLMN}, which gives the stated Lam\'e moduli.\EEE
\end{proof}

\begin{remark}
The proof gives more than Theorem~\ref{thm:main} states. By Proposition~\ref{prop:rellich} and Lemma~\ref{lem:reduced}, the Morse index of $q_s$ is nondecreasing in $s\in(0,1]$ and jumps by $\dim\mathcal K_s$ at each conjugate parameter. This is the Morse--Smale index theorem for the family $(y_s)$. \MMM In particular,
\[
 \operatorname{ind}q_1=\sum_{0<s<1}\dim\mathcal K_s .
\]
This formula also holds when $\mathcal K_1\neq\{0\}$. By negativity of the crossing form at $s=1$, the eigenvalues reaching zero there are positive just to the left of $1$ and do not contribute to the Morse index at $1$.\EEE{} \MMM Moreover, $\operatorname{ind}q_s\ge1$ for every $s\in(s_1,1]$, where $s_1$ is the smallest conjugate parameter. Approximating a negative direction of $q_s$ in $\Hz$ by some $v\in C_c^\infty(\Omega;\R^3)$ and arguing as at the end of the proof of Theorem~\ref{thm:instability}, we see that each such $y_s$ is a real-analytic, globally injective equilibrium that is not a local minimiser. This gives the statement of \cite[Theorem~1.1]{DLMN} on the ball for a whole interval of explicit boundary values.\EEE
\end{remark}

\begin{remark}
The same argument applies to the original example of \cite{DLMN}. Their reference body is convex with analytic boundary and contains its centre in its interior, so $Z\cdot n>0$ on its boundary, and the negative direction is \cite[Theorem~3.8]{DLMN}. The ball has the advantage of aspect ratio one, moderate volume ratios and a large negative margin.
\end{remark}

\section{Numerical location of the first conjugate parameter}\label{sec:numerics}

The proofs above do not use numerics. For completeness we report a Galerkin computation of the smallest conjugate parameter $s_1$. Writing $v=A\,e(st)+B\,n(st)+C\,e_3$ in the frame that rotates with $y_s$, the coefficients of $q_s$ become polynomials in $X$. We take $(A,B,C)=(1-|\xi|^2)\,p(\xi)$ with $\xi=(X-x_c)/R$ and $p$ a vector of polynomials of total degree at most $n$, which gives $3\binom{n+3}{3}$ unknowns, and normalise by the $L^2$ mass.

The trial spaces are subspaces of $\Hz$. By the min--max principle, the lowest Ritz value bounds the lowest continuum eigenvalue of $L_s$ from above. Hence the parameter $s_n$ at which the discrete lowest eigenvalue vanishes satisfies $s_1\le s_n$, up to rounding errors in the assembly. With interval arithmetic this becomes a certified upper bound. The rotation $X-x_c\mapsto\operatorname{diag}(1,-1,-1)(X-x_c)$, combined with the same rotation of the deformed configuration, leaves the problem invariant and splits the Hessian into even and odd parts.

\begin{center}
\begin{tabular}{rrcc}
\toprule
$n$ & unknowns & odd crossing $s_n$ & even crossing $s_n$\\
\midrule
6 & 252 & 0.175567245 & 0.175643951\\
10 & 858 & 0.171994022 & 0.172115839\\
12 & 1365 & 0.171977291 & 0.172099328\\
20 & 5313 & 0.171976860 & ---\\
\bottomrule
\end{tabular}
\end{center}

Thus $s_1\le0.17199$, and the computations indicate $s_1\approx0.171977$. The odd and even crossings are only about $1.2\times10^{-4}$ apart, and the lowest even and odd eigenvalues remain close over the whole range $s\in[0,0.65]$. We do not claim that the continuum kernel at $s_1$ is simple or that it lies in the odd sector. As a consistency check, the slope $\partial_s q_s[\phi]=-0.2092185$ of the normalised critical mode agrees with the boundary integral in \eqref{eq:rellich} divided by $s$, to $2\times10^{-7}$ at $n=18$ and to $10^{-8}$ at $n=20$.

A formal one-mode Lyapunov--Schmidt expansion at the odd crossing yields a cubic coefficient that is about $10^{-4}$ of each of its two cancelling contributions. Galerkin errors bias it upwards, and the nearby even crossing limits the range of a one-mode expansion. We therefore draw no conclusion about the direction or stability of the bifurcating branch.

\section{Concluding remarks}\label{sec:concluding}

Theorem~\ref{thm:main} answers Ball's question for smooth equilibria, but several questions remain. \MMM Our construction leaves open whether a strictly polyconvex elastic energy can admit two distinct global minimisers on a ball with the same embedded boundary values. We make no minimality claim for the bifurcating equilibria.\EEE{} The bifurcation diagram near $s_1$, including the multiplicity of the kernel and the direction of the branch, is open. Finally, the stretches in our example are large; non-uniqueness with moderate strains and physically motivated boundary values remains to be found.

\MMM One possible route to the question for minimisers is a symmetry of the boundary values. Let $\Theta=\operatorname{diag}(1,-1,-1)$ and $\sigma(X)=x_c+\Theta(X-x_c)$, the rotation used in Section~\ref{sec:numerics}; in the coordinates $(r,t,z)$ it reads $\sigma(r,t,z)=(r,-t,-z)$. Then $y\circ\sigma=\Theta y$, and \eqref{eq:family} gives $y_s\circ\sigma=\Theta y_s$ for every $s$. Since $W$ is objective and isotropic, $\Theta\in SO(3)$ and $\sigma(\Omega)=\Omega$, the map $u\mapsto\Theta u\circ\sigma$ preserves the energy and the boundary values $y_s|_{\partial\Omega}$, and it maps minimisers to minimisers and equilibria to equilibria. Consequently, either every global minimiser for these boundary values is invariant under this map, or there are at least two global minimisers. Likewise, if the equilibrium $u$ of Theorem~\ref{thm:main} is not invariant, then $y_s$, $u$ and $\Theta u\circ\sigma$ are three distinct smooth equilibria with the same boundary values. We have not determined whether $u$ is invariant; this is related to the symmetry sector of $\mathcal K_{s_*}$, which the computations of Section~\ref{sec:numerics} do not resolve.\EEE

\section*{Acknowledgements}
The construction rests on the helical equilibrium of L.~De Lorenzis, R.~J.~Martin and P.~Neff \cite{DLMN}. This work was supported
by the CSF-FWF project 26-21585K. MK was further supported by the Strategy
AV21 program ``AI: Artificial Intelligence for Science and Society'' and by
the EU/M\v{S}MT \v{C}R under the ROBOPROX project
(reg.\ no.\ CZ.02.01.01/00/22\_008/0004590). MH was further supported by
internal funding of the Czech Technical University in Prague.

\section*{Declaration on the use of generative AI}
The generative AI system Claude (Anthropic) was used to check derivations, to reproduce and cross-check the numerical computations, and to draft this manuscript.  The authors have reviewed the text and take full responsibility for its content.

\end{document}